\documentclass[11pt]{amsart}
\usepackage[T1]{fontenc}
\usepackage{lmodern,amssymb}
\usepackage[a4paper,top=25mm,bottom=26mm,left=26mm,right=26mm]{geometry}
\usepackage{microtype}
\DeclareMicrotypeSet[expansion]{latintext}{encoding=T1}
\UseMicrotypeSet[expansion]{latintext}
\usepackage[hidelinks]{hyperref}
\usepackage{bookmark}
\hypersetup{pdftitle={Tetravalent edge-transitive Cayley graphs on non-abelian simple groups}}

\DeclareMathOperator{\Aut}{Aut}

\DeclareMathOperator{\GL}{GL}
\DeclareMathOperator{\Cay}{Cay}
\DeclareMathOperator{\Cos}{Cos}
\DeclareMathOperator{\im}{im}
\newcommand{\F}{\mathbb F}
\newcommand{\EE}{\mathcal E}

\newtheorem{theorem}{Theorem}[section]
\newtheorem{lemma}[theorem]{Lemma}
\newtheorem{proposition}[theorem]{Proposition}
\newtheorem{example}[theorem]{Example}
\newtheorem{corollary}[theorem]{Corollary}
\theoremstyle{definition}
\newtheorem{remark}[theorem]{Remark}

\title[Tetravalent Cayley graphs]{Tetravalent edge-transitive Cayley graphs on non-abelian simple groups}
\newcommand*{\NameYDL}{Yuan-Dong Li}
\newcommand*{\ContactName}{Jin-Xin Zhou}
\newcommand*{\NameJJL}{Jing-Jian Li}
\newcommand*{\NameHY}{Hao Yu}
\newcommand*{\ContactEmail}{jxzhou@bjtu.edu.cn}
\newcommand*{\ContactInstitution}{School of Mathematics and Statistics, Beijing Jiaotong University}
\newcommand*{\BeijingAddress}{No.~3 Shangyuancun, Haidian District, Beijing 100044, China}
\newcommand*{\GuangxiInstitution}{School of Mathematics \& Guangxi Base, Tianyuan Mathematical Center in Southwest China \&\\
  Guangxi Center for Mathematical Research \& Center for Applied Mathematics of Guangxi (GXU)}
\newcommand*{\GuangxiAddress}{Guangxi University, No.~100 Daxue East Road, Xixiangtang District, Nanning, Guangxi 530004, China}

\newcommand*{\AuthorMetadata}{\NameYDL, \ContactName, \NameJJL, \NameHY}
\newcommand*{\AuthorByline}{%
  \NameYDL\textsuperscript{a}, \ContactName\textsuperscript{a,*},
  \NameJJL\textsuperscript{b}, and \NameHY\textsuperscript{b}}
\newcommand*{\MailLink}[1]{\href{mailto:#1}{\texttt{#1}}}
\newcommand{\AuthorBlock}{%
  \begingroup
  \centering\setlength{\parskip}{0pt}%
  {\normalsize\AuthorByline\par}
  \vspace{6pt}%
  \fontsize{9}{11}\selectfont
  \textsuperscript{a}\,\ContactInstitution,\\
  \BeijingAddress\par
  \vspace{3pt}%
  \textsuperscript{b}\,\GuangxiInstitution,\\
  \GuangxiAddress\par
  \vspace{5pt}%
  \textsuperscript{*}\,Corresponding author. \ContactName\quad\MailLink{\ContactEmail}\par
  \endgroup
}
\newcommand*{\OtherEmails}{%
  \MailLink{23111509@bjtu.edu.cn} (Y.-D. Li),
  \MailLink{lijjhx@gxu.edu.cn} (J.-J. Li),
  \MailLink{haoyu@gxu.edu.cn} (H. Yu)}

\author[Y.-D. Li]{\NameYDL}
\author[J.-X. Zhou]{\ContactName}
\author[J.-J. Li]{\NameJJL}
\author[H. Yu]{\NameHY}
\makeatletter
\renewcommand{\@setauthors}{\vspace{5pt}\AuthorBlock\vspace{5pt}}
\makeatother
\hypersetup{pdfauthor={\AuthorMetadata}}
\thanks{\textit{Other emails.} \OtherEmails.}

\begin{document}

\begin{abstract}
We classify the finite non-abelian simple groups $T$ that admit a connected tetravalent edge-transitive non-normal Cayley graph. Such a graph exists if and only if $T$ is isomorphic to $M_{11}$, $A_{2^a-1}$ ($a\ge 3$), or $A_m$ with $m\in\{23,35,71,143,431,11663\}$. The groups admitting a $1$-transitive graph of this kind are precisely the $A_{2^a-1}$ with $a\ge 3$. For half-arc-transitive graphs the range is $a\ge 4$. We also show that $T$ admits a connected non-normal Cayley digraph of out-valency $2$ if and only if $T$ is isomorphic to $A_{2^a-1}$ for some $a\ge 4$.
\end{abstract}

\maketitle

\section{Introduction}\label{sec:intro}

Throughout this paper, all groups are finite, and all graphs are finite, simple, and undirected unless specified. Let $\Gamma$ be a graph. Denote by $V\Gamma$, $E\Gamma$, and $\Aut(\Gamma)$ its vertex set, edge set, and full automorphism group, respectively. For a positive integer $s$, an $(s+1)$-tuple $(v_0, v_1, \dots, v_s)$ of vertices of $\Gamma$ is an \emph{$s$-arc} if $v_i$ is adjacent to $v_{i+1}$ for $0\leq i\leq s-1$ and $v_{i-1}\neq v_{i+1}$ for $1\leq i\leq s-1$. A $1$-arc is also called an \emph{arc}. Use $A\Gamma$ to denote the arc set of $\Gamma$.
Let $G\leq\Aut(\Gamma)$. We say that $\Gamma$ is \emph{$G$-vertex-transitive} or \emph{$G$-edge-transitive} if $G$ is transitive on $V\Gamma$ or $E\Gamma$, respectively. If $G$ is transitive on $V\Gamma$ and $E\Gamma$ but not on $A\Gamma$, then $\Gamma$ is said to be \emph{$G$-half-arc-transitive} or \emph{$(G, \frac{1}{2})$-arc-transitive}. For a positive integer $t$, we say that $\Gamma$ is \emph{$(G, t)$-arc-transitive} if $G$ acts transitively on the set of $t$-arcs of $\Gamma$. For $s\in\mathbb{N}\cup\{\frac{1}{2}\}$, we say that $\Gamma$ is \emph{$(G, s)$-transitive} if it is $(G, s)$-arc-transitive but not $(G,\lfloor s+1\rfloor)$-arc-transitive. When no group is specified, transitivity properties refer to $\Aut(\Gamma)$.

Let $T$ be a group and let $S$ be a subset of $T\setminus\{1\}$. The \emph{Cayley digraph} $\Cay(T,S)$ of $T$ with respect to $S$ has vertex set $T$ and arc set $\{(x,sx):x\in T,\ s\in S\}$. It is connected if and only if $\langle S\rangle=T$. If $S$ is inverse-closed, that is, $S^{-1}= \{s^{-1} : s\in S\}=S$, then $\Cay(T, S)$ can be viewed as a graph by identifying the two opposite arcs $(g, sg)$ and
$(sg, g)$ as an edge $\{g, sg\}$. Thus, a Cayley graph is a special case of a Cayley digraph. For each $g\in T$, let $R(g)$ denote the permutation $x\mapsto xg$ of $T$. The right regular representation $R(T)=\{R(g):g\in T\}$ is a regular subgroup of $\Aut(\Cay(T,S))$, so $\Cay(T,S)$ is vertex-transitive. Following Xu~\cite{Xu}, a Cayley graph or digraph $\Gamma=\Cay(T, S)$ is called \emph{normal} if $R(T)\unlhd\Aut(\Gamma)$, and \emph{non-normal} otherwise. When $\Gamma$ is normal, its full automorphism group is given by
\[
\Aut(\Cay(T,S))=R(T)\rtimes\Aut(T,S),
\]
where $\Aut(T,S)=\{\sigma\in\Aut(T):S^\sigma=S\}$ is the setwise stabilizer of $S$ in $\Aut(T)$; see~\cite[Lemma~2.1]{FLX}. If $\Gamma$ is connected, then $\langle S\rangle=T$, so $\Aut(T,S)$ acts faithfully on $S$.

In 1996, Li~\cite{Li} initiated the study of cubic edge-transitive Cayley graphs on finite non-abelian simple groups. The classification of connected cubic edge-transitive non-normal Cayley graphs on such groups was completed in 2007 (see \cite{Praeger1999,XFWX1,XFWX2}). Up to isomorphism, there are only two such graphs, both $5$-arc-transitive Cayley graphs on $A_{47}$.

For the tetravalent case, a major theme has been the following classification problem.

\medskip
\noindent{\bf Problem~A.}\ Classify finite non-abelian simple groups that admit a connected tetravalent edge-transitive non-normal Cayley graph.

\medskip
This paper completely solves this problem, and in particular shows that among all non-alternating finite non-abelian simple groups, $M_{11}$ is the unique group admitting a connected tetravalent edge-transitive non-normal Cayley graph.

In 2004, Fang, Li and Xu~\cite[Theorem~1.1 and Table~1]{FLX} obtained a list of candidates for Problem~A. The list includes an infinite family of alternating groups, several sporadic groups and several families of simple groups of Lie type. As noted by Du and Feng~\cite{DF}, $A_{23}$ was inadvertently omitted from the table. The question of which candidates actually occur was later highlighted by Xia~\cite[Problem~2.4]{Xia}.

In the $2$-arc-transitive case, Du and Feng~\cite[Theorem~1.1 and p.~4566]{DF} showed that exactly seven simple groups occur. For $2$-transitive graphs (that is, $2$-arc-transitive but not $3$-arc-transitive), Fang, Wang and Zhou~\cite{FWZ} proved that only $M_{11}$ occurs and that there are exactly two such graphs up to isomorphism.

On the constructive side, examples on alternating groups were obtained by Conder~\cite{Conder}, Spiga and Xia~\cite{SX}, and Xia~\cite{Xia}. We settle the non-$2$-arc-transitive case by determining separately the groups admitting $1$-transitive graphs and those admitting half-arc-transitive graphs.

Let
\begin{equation}\label{eq:exceptions}
\begin{split}
\EE_1 &=\{A_{2^a-1}:a\ge 3\},\\
\EE_2 &=\{M_{11}, A_{23},A_{35},A_{71},A_{143},A_{431},A_{11663}\}.
\end{split}
\end{equation}
Our main theorem is as follows.

\begin{theorem}\label{thm:main}
Let $T$ be a finite non-abelian simple group. Then $T$ admits a connected tetravalent edge-transitive non-normal Cayley graph if and only if $T$ is isomorphic to a group in $\EE_1\cup\EE_2$.

Furthermore, let $\Gamma=\Cay(T, S)$ be a connected tetravalent edge-transitive Cayley graph. Then one of the following holds:
\begin{enumerate}
  \item $\Aut(\Gamma)=R(T)\rtimes\Aut(T,S)$;
  \item $R(T)$ is not normal in $\Aut(\Gamma)$, and either
   \begin{enumerate}
     \item $\Gamma$ is $t$-transitive with $t\in\{\frac{1}{2},1\}$, and $T$ is isomorphic to a group in $\EE_1$; or
     \item $\Gamma$ is $2$-arc-transitive and $T$ is isomorphic to a group in $\EE_2$.
   \end{enumerate}
\end{enumerate}
\end{theorem}

By~\cite{KL}, the only alternating groups of Lie type are $A_5$, $A_6$ and $A_8$. Since none of them belongs to $\EE_1\cup\EE_2$, Theorem~\ref{thm:main} immediately yields the following corollary.

\begin{corollary}\label{cor:lie}
{\rm (1)}\ Every connected tetravalent edge-transitive Cayley graph on a finite simple group of Lie type is normal.

{\rm (2)}\ Among all non-alternating finite non-abelian simple groups, $M_{11}$ is the unique group admitting a connected tetravalent edge-transitive non-normal Cayley graph.
\end{corollary}

We now distinguish the two cases in Theorem~\ref{thm:main}(2)(a).

\begin{corollary}\label{cor:split}
Let $T$ be a finite non-abelian simple group. Then the following hold.

{\rm (1)}\ $T$ admits a connected tetravalent $1$-transitive non-normal Cayley graph if and only if $T\cong A_{2^a-1}$ for some $a\ge 3$.

{\rm (2)}\ $T$ admits a connected tetravalent half-arc-transitive non-normal Cayley graph if and only if $T\cong A_{2^a-1}$ for some $a\ge 4$.
\end{corollary}

Problem~A is also related to the study of Cayley digraphs of out-valency $2$ on non-abelian simple groups. In 1998, Li~\cite[Theorem~1.3]{Li1998} proved that all connected Cayley digraphs of out-valency $2$ on ${\rm PSL}_2(q)$ are normal. Much effort has been made to extend this seminal result to all non-abelian simple groups (see \cite[Proposition~3.2]{BLX}, \cite[Corollary~1.2]{FLX} and \cite[Theorem~1.1]{FLWX}). These results leave $A_{2^a-1}$ and certain simple groups of Lie type in characteristic~$2$ as possible exceptions.

The following application determines which non-abelian simple groups admit a connected non-normal Cayley digraph of out-valency $2$.

\begin{corollary}\label{cor:directed}
Let $T$ be a non-abelian simple group. Then $T$ admits a connected non-normal Cayley digraph of out-valency $2$ if and only if $T$ is isomorphic to $A_{2^a-1}$ for some $a\ge 4$.
\end{corollary}

To end this section, we introduce some notation that will be used in this paper. We adopt right permutation actions, composing permutations from left to right, and write $x^g=g^{-1}xg$. Linear representations act on column vectors on the left, so that $\rho(x^g)=\rho(g)^{-1}\rho(x)\rho(g)$. A permutation group is \emph{semiregular} if all of its point-stabilizers are trivial, and \emph{regular} if it is both transitive and semiregular. A subgroup $B$ of a group $X$ is \emph{core-free} if its core $\bigcap_{x\in X} B^x$ in $X$ is trivial. We write $C_m$ for the cyclic group of order $m$ and $D_{2m}$ for the dihedral group of order $2m$. Throughout, all modules are finite-dimensional, and irreducible modules are nonzero.

For a graph $\Gamma$, a vertex $v\in V\Gamma$, and a subgroup $A\le\Aut(\Gamma)$, let $\Gamma(v)$ denote the neighborhood of $v$ in $\Gamma$, let $A_v$ be the stabilizer of $v$ in $A$, let $A_v^{[1]}$ be the kernel of the action of $A_v$ on $\Gamma(v)$, and let $A_v^{\Gamma(v)}\cong A_v/A_v^{[1]}$ be the induced local permutation group. For adjacent vertices $u,v\in V\Gamma$, write $A_{uv}=A_u\cap A_v$.
For an intransitive normal subgroup $N\unlhd A$, the \emph{normal quotient graph} $\Gamma_N$ has the set of $N$-orbits on $V\Gamma$ as its vertex set, with two distinct $N$-orbits adjacent in $\Gamma_N$ if and only if some edge of $\Gamma$ joins a vertex in one to a vertex in the other. If $\Gamma$ and $\Gamma_N$ have the same valency (equivalently, each $N$-orbit is an independent set and the edges between any two adjacent $N$-orbits form a perfect matching), then $\Gamma$ is called a \emph{normal $N$-cover} (or simply a \emph{normal cover}) of $\Gamma_N$.

The remainder of the paper is organized as follows. Section~\ref{sec:stabilizer} establishes some useful properties of the vertex-stabilizers of tetravalent $t$-transitive graphs with $t\in\{\frac{1}{2},1\}$. In Section~\ref{sec:central}, we consider the graphs $\Gamma=\Cay(T,S)$ in Problem~A that are not $2$-arc-transitive. A lower bound on the dimensions of certain irreducible $\F_2$-representations (Proposition~\ref{lem:dimension}) enables us to show that $R(T)$ centralizes the largest normal $2$-subgroup of $\Aut(\Gamma)$. This allows us to determine the normal closure of $R(T)$ in $\Aut(\Gamma)$ (Theorem~\ref{thm:normal}).
In Section~\ref{sec:constructions} we present some examples of tetravalent $t$-transitive Cayley graphs on $A_{2^a-1}$ with $t\in\{\frac{1}{2},1\}$.
Finally, in Section~\ref{sec:completion}, we prove Theorem~\ref{thm:main} and Corollaries~\ref{cor:split} and~\ref{cor:directed}.

\section{\texorpdfstring{The vertex-stabilizers of tetravalent $t$-transitive graphs with $t\in\{\frac{1}{2},1\}$}{The vertex-stabilizers of tetravalent t-transitive graphs with t = 1/2 or 1}}\label{sec:stabilizer}

\subsection{Two group-theoretic lemmas}
Denote by $\F_2$ the field of order $2$. Let $G$ be a finite group. For an $\F_2G$-module $V$, we write $C_V(G)=\{v\in V\ :\ gv=v\text{ for all }g\in G\}$ for the fixed-point subspace of $G$.

\begin{lemma}\label{lem:basic}
Let $G$ be a finite $2$-group.
\begin{enumerate}
\item Every nonzero finite-dimensional $\F_2G$-module $V$ has a nonzero fixed-point subspace, that is, $C_V(G)\ne 0$.
\item Let $\Aut^\Phi(G)=\langle \alpha\in\Aut(G) : g^\alpha\Phi(G)=g\Phi(G),\forall g\in G\rangle$, where $\Phi(G)$ is the Frattini subgroup of $G$. Then $\Aut^\Phi(G)$ is a normal $2$-subgroup of $\Aut(G)$, and $\Aut(G)/\Aut^\Phi(G)\leq\Aut(G/\Phi(G))$.
\end{enumerate}
\end{lemma}
\begin{proof}
For~(1), every nontrivial $G$-orbit on $V$ has even size, so $|C_V(G)|\equiv |V|\equiv 0\pmod 2$; since $0\in C_V(G)$, it follows that $C_V(G)$ contains a nonzero vector.

For~(2), one may see \cite[pp.~81--83]{Menegazzo}.
\end{proof}

The following lemma is due to Sims~\cite{Sims} (see also Glauberman~\cite[Proposition~2.1]{Gla}).

\begin{lemma}\label{lem:sims}
Let $P$ be a group of order $2^t$ with $t\geq1$, let $J_-,J_+$ be two isomorphic subgroups of $P$ of index~$2$, and let $\varphi:J_-\to J_+$ be an isomorphism. Let $N$ be the subgroup generated by all subgroups $D\le J_-$ satisfying $\varphi(D)=D$ (setwise). Then $N\unlhd P$ and $\varphi(N)=N$. Moreover, if $N=1$, then there exist involutions $x_1,\ldots,x_t\in P$ such that
\begin{equation}\label{eq:chain}
\begin{gathered}
P=\langle x_1,\ldots,x_t\rangle,\qquad
|\langle x_1,\ldots,x_i\rangle|=2^i\quad(1\le i\le t),\\
\varphi(x_i)=x_{i+1}\qquad(1\le i<t).
\end{gathered}
\end{equation}
\end{lemma}

Notice that the prefix orders in~\eqref{eq:chain} imply that every element $p\in P$ has a unique expression of the form
\begin{equation}\label{eq:normalform}
p=x_1^{a_1}\cdots x_t^{a_t},\qquad a_i\in\{0,1\},
\end{equation}
since each subgroup $\langle x_1,\ldots,x_{i-1}\rangle$ has index~$2$ in $\langle x_1,\ldots,x_i\rangle$ with right coset representatives $1$ and $x_i$.

\subsection{Structure of vertex-stabilizers}

The following lemma concerns the order of vertex-stabilizers of connected tetravalent edge-transitive graphs.

\begin{lemma}\label{lem:local}
Let $\Gamma$ be a connected tetravalent graph, and let $A\le\Aut(\Gamma)$ be vertex- and edge-transitive on $\Gamma$. Then $A$ is not $2$-arc-transitive on $\Gamma$ if and only if $A_v$ is a $2$-group, where $v\in V(\Gamma)$. Moreover, if $A_v^{\Gamma(v)}$ is semiregular, then $A_v$ acts faithfully on $\Gamma(v)$ and $|A_v|\le 4$.
\end{lemma}
\begin{proof}
Since $A$ is vertex- and edge-transitive on $\Gamma$, either $A_v$ is transitive on $\Gamma(v)$ or $A_v$ has two orbits on $\Gamma(v)$ of size $2$. Since $\Gamma$ has valency $4$, it follows that $A_v^{\Gamma(v)}$ is a $\{2, 3\}$-group, and $A$ is not $2$-arc-transitive if and only if $3 \nmid |A_v^{\Gamma(v)}|$. Thus $A$ is not $2$-arc-transitive if and only if $A_v^{\Gamma(v)}$ is a $2$-group, which is equivalent to $A_v$ being a $2$-group. Indeed, if the local group is a $2$-group, any element of odd order in $A_v$ fixes all neighbors of each vertex it fixes, and hence is trivial by connectedness.

Next suppose that $A_v^{\Gamma(v)}$ is semiregular. For any $w\in V(\Gamma)$, let $A_w^{[1]}$ be the kernel of $A_w$ acting on $\Gamma(w)$. Take an arbitrary $u\in\Gamma(v)$. Since $A_v^{\Gamma(v)}$ is semiregular on $\Gamma(v)$, we have $A_{vu}=A_v^{[1]}$, and then $A_u^{[1]}\leq A_{vu}$. Since $A$ is vertex-transitive on $\Gamma$, it follows that $A_u^{[1]}=A_v^{[1]}=A_{vu}$. Since $\Gamma$ is connected, we conclude that $A_v^{[1]}$ fixes all vertices of $\Gamma$, and hence $A_v^{[1]}=1$. This implies that $A_v$ acts faithfully on $\Gamma(v)$ and $|A_v|\le 4$.
\end{proof}

Let $\Gamma$ be a connected tetravalent graph, let $A\le\Aut(\Gamma)$ be vertex- and edge-transitive on $\Gamma$ and let $v\in V(\Gamma)$. By Lemma~\ref{lem:local}, whenever $A_v$ is a $2$-group and the local action is not semiregular, the local permutation group $A_v^{\Gamma(v)}$ is permutation-isomorphic to one of
\[
\mathcal L_{2,1}=\langle(1\ 2),(3\ 4)\rangle,
\qquad
\mathcal L_{2,2}=D_8
\]
in their natural actions on $\{1,2,3,4\}$. Viewing $\mathcal L_{2,2}=D_8$ as the wreath product $C_2\wr C_2$ preserving the blocks $\{1,2\}$ and $\{3,4\}$, its base group is $\mathcal L_{2,1}\cong C_2^2$, and every point-stabilizer in $D_8$ lies inside this base group. Let $P$ be the preimage of $\mathcal L_{2,1}$ in $A_v$. Then $P$ has two orbits of size~$2$ on $\Gamma(v)$, contains $A_{vu}$ for every $u\in\Gamma(v)$, and satisfies
\begin{equation}\label{eq:chi}
|A_v: P|=\chi,\qquad |P|=2^t,\qquad t\ge 2,
\qquad |A_{vu}|=2^{t-1}
\end{equation}
for $\chi\in\{1,2\}$.
The following proposition gives a description of the structure of $A_v$ for the case when $A_v^{\Gamma(v)}\cong \mathcal L_{2,\chi}$ for $\chi\in\{1,2\}$.

\begin{proposition}\label{lem:graphchain}
Let $\Gamma$ be a connected tetravalent graph, let $v\in V\Gamma$, and let $A\le\Aut(\Gamma)$ be vertex- and edge-transitive with local permutation group $A_v^{\Gamma(v)}$ permutation-isomorphic to $\mathcal L_{2,\chi}$ for $\chi\in\{1,2\}$. Let $P\le A_v$ be defined as in~\eqref{eq:chi}. Then the following hold.
\begin{enumerate}
  \item There exist $g\in A$ and involutions $x_1,\ldots,x_t\in P$ satisfying~\eqref{eq:chain} with respect to $\varphi(x)=x^g$ such that
\(H=\langle P,g\rangle\unlhd A\) and \( |A:H|\le 2.\)
  \item Every perfect subgroup of $A$ is contained in $H$.
\end{enumerate}
\end{proposition}
\begin{proof}
Choose neighbors $u, w\in\Gamma(v)$ lying in the two distinct $P$-orbits on $\Gamma(v)$, respectively. Then there exists $g\in A$ such that $\{v, u\}^g=\{v, w\}$. If $A$ is not arc-transitive on $\Gamma$, then we must have $(v, u)^g=(w, v)$. If $A$ is arc-transitive on $\Gamma$, then we may assume that $g$ sends $(v, u)$ to $(w, v)$.  Then $v^{g}=w$ and $v^{g^{-1}}=u$.
Let $H=\langle P, g\rangle$. Clearly, $\Gamma(v)=u^P\cup w^P$. This implies that the $H$-orbit $v^H$ contains $\Gamma(v)$. Take an arbitrary vertex $v^h$ in $v^H$ for some $h\in H$. Then $\Gamma(v^h)=(u^h)^{P^h}\cup (w^h)^{P^h}$, $w^h=(v^h)^{g^h}$ and $u^h=(v^h)^{{g^h}^{-1}}$. This implies that $\Gamma(v^h)\subseteq v^H$. By connectedness of $\Gamma$, it follows that $H$ acts transitively on $V\Gamma$. Since $P\le H_v\le A_v$, we obtain
\[
|A:H|=|A_v:H_v|\le |A_v: P|=\chi\le 2,
\]
and hence $H\unlhd A$.

Now set $J_-=A_{uv}$ and $J_+=A_{vw}$. Then $J_-, J_+\leq P$, and since $|u^P|=|w^P|=2$, we have $|P:J_-|=|P:J_+|=2$. Moreover, $(u,v)^g=(v,w)$ gives $J_-^g=J_+$.

Applying Lemma~\ref{lem:sims} to the conjugation isomorphism $\varphi:J_-\to J_+$, $x\mapsto x^g$, we obtain a subgroup $N\le J_-$ that is normal in $P$ and normalized by $g$, and hence normal in $H$. Since $N\le A_v$ fixes $v$ and $H$ is transitive on $V\Gamma$, the normal subgroup $N$ fixes every vertex of $\Gamma$, forcing $N=1$. So Lemma~\ref{lem:sims} provides the required involutions $x_1,\ldots,x_t\in P$. Finally, $A/H$ has order at most~$2$ and is therefore abelian, so every perfect subgroup of $A$ lies in $H$.
\end{proof}

\subsection{\texorpdfstring{A lower bound for the dimension of irreducible $\F_2H$-modules}{A lower bound for the dimension of irreducible F2H-modules}}\label{sec:dimension}

We now prove a proposition which plays a crucial role in the proof of our main theorem.

\begin{proposition}\label{lem:dimension}
Let $H, P, g, t$ be defined as in Proposition~\ref{lem:graphchain}. If $t\geq2$ and $U$ is an irreducible $\F_2H$-module on which $H$ has noncyclic image, then
\[
\dim_{\F_2}U\ge t+2.
\]
\end{proposition}
\begin{proof}
In view of Proposition~\ref{lem:graphchain}, $P$ is generated by involutions $x_1,\ldots,x_t$ satisfying
\(
|\langle x_1,\ldots,x_i\rangle|=2^i (1\le i\le t),
\)
and $H=\langle P, g\rangle$ with $x_i^g=x_{i+1}$ for $1\le i<t$.

View every vector of $U$ as a column vector. Let $\rho:H\to\GL(U)$ be the representation afforded by $U$, and set
\[
G=\rho(g),\qquad X_i=\rho(x_i)\quad(1\le i\le t),\qquad d=\dim_{\F_2}U.
\]
Then $X_{i+1}=G^{-1}X_iG$ for $1\le i<t$. We shall finish the proof by the following two steps.

\medskip
\noindent{\bf Step~1.}\ $d\ge t+1$.
\medskip

Define $P_i=\langle x_1,\ldots,x_i\rangle$ and $F_i=C_U(P_i)$ for $1\le i\le t$, with $F_0=U$. By Lemma~\ref{lem:basic}(1), $F_t\ne 0$. Since $x_i=x_1^{g^{i-1}}$ for all $i$, we have $H=\langle x_1,g\rangle$; if $X_1=I$ ($I$ denotes the identity matrix in $\GL(U)$),  then every $X_i=I$ and $\rho(H)=\langle G\rangle$ would be cyclic, contrary to hypothesis. Thus $F_1<U$.

For $1\le i<t$, we have $G^{-1}F_i=C_U(P_i^g)$, which is precisely the fixed space of $\langle X_2,\ldots,X_{i+1}\rangle$.
Consequently,
\begin{equation}\label{eq:fixedchain}
F_{i+1}=F_i\cap G^{-1}F_i\qquad(1\le i<t).
\end{equation}
If $F_{i+1}=F_i$ for some $1\le i<t$, then $F_i\subseteq G^{-1}F_i$, and equality of dimensions yields $G^{-1}F_i=F_i$. Thus $F_i$ is $G$-invariant and centralized by $X_1$, making it an $H$-submodule of $U$ satisfying
\[
0\ne F_t\le F_i\le F_1<U,
\]
contradicting the irreducibility of $U$. Hence we have a strictly descending chain
\begin{equation}\label{eq:strictchain}
U=F_0>F_1>\cdots>F_t\ne 0,
\end{equation}
which immediately yields $d\ge t+1$.

\medskip
\noindent{\bf Step~2.}\ $d\geq t+2$.
\medskip

Suppose for a contradiction that $d=t+1$. Then every step in~\eqref{eq:strictchain} has codimension~$1$. Since $X_1$ fixes $F_1$, it follows that $F_1$ is contained in the null space of $X_1-I$, and hence $X_1-I$ has rank $1$ as $X_1\neq I$. So there exist two nonzero vectors $u_1, f_1\in U$ such that $X_1-I=u_1f_1^T$, where $f_1^T$ is the transpose of $f_1$.
Since $X_i=G^{-(i-1)}X_1G^{i-1}$, we may write
\begin{equation}\label{eq:rankone}
\begin{gathered}
X_i=I+u_if_i^T,\qquad
u_i=G^{-(i-1)}u_1,\qquad f_i^T=f_1^TG^{i-1}, \qquad 1\leq i\leq t.
\end{gathered}
\end{equation}

Because $X_i^2=I$ and $\operatorname{char}(\F_2)=2$, we have
\[
0=(X_i-I)^2=(f_i^Tu_i)\,u_if_i^T,
\]
and therefore $f_i^Tu_i=0$ for $1\le i\le t$.

Consider the subspace
\[
M=\langle G^ju_1:j\in\mathbb Z\rangle\le U.
\]
Clearly $M$ is $G$-invariant, and since $(X_1-I)M\subseteq\langle u_1\rangle\le M$, it is also $X_1$-invariant. Thus $M$ is a nonzero $H$-submodule of $U$, so $M=U$ by irreducibility.

We claim the $d$ vectors
\[
u_1,G^{-1}u_1 (=u_2),\ldots,G^{-(d-1)}u_1
\]
are linearly independent. Otherwise, if there were a minimal $r<d$ with
\[
G^{-r}u_1\in\langle u_1,G^{-1}u_1,\ldots,G^{-(r-1)}u_1\rangle,
\]
then the span on the right would be $G^{-1}$-invariant and hence (by invertibility of $G$ and finite-dimensionality) $G$-invariant, containing the entire $\langle G\rangle$-orbit of $u_1$ and contradicting $M=U$. In particular, since $t=d-1$,
\begin{equation}\label{eq:independent}
u_1,\ldots,u_t\quad\text{are linearly independent}.
\end{equation}

Now write any $p\in P$ in the normal form $p=x_1^{a_1}\cdots x_t^{a_t}$ ($a_i\in\{0,1\}$) of~\eqref{eq:normalform}. Applying the identity
\[
A_1\cdots A_t-I=\sum_{i=1}^t(A_i-I)A_{i+1}\cdots A_t
\]
to $\rho(p)=X_1^{a_1}\cdots X_t^{a_t}$ gives
\begin{equation}\label{eq:telescope}
\rho(p)-I=\sum_{i:a_i=1}
u_i\bigl(f_i^TX_{i+1}^{a_{i+1}}\cdots X_t^{a_t}\bigr).
\end{equation}
Each functional $f_i^TX_{i+1}^{a_{i+1}}\cdots X_t^{a_t}$ is nonzero because the operator on the right of $f_i^T$ is invertible.

For a matrix $X$ in $\operatorname{End}(U)$, use $\im(X)$ to denote the subspace of $U$ spanned by the columns of $X$. Suppose that $\im(\rho(p)-I)\subseteq\langle u_k\rangle$ for some $k\in\{1,\ldots,t\}$. Then each column of $\rho(p)-I$ is a multiple of $u_k$.
Take an arbitrary $i\ne k$. Suppose that $a_i=1$. By~\eqref{eq:independent}, we may choose a $\lambda\in U$ such that $\lambda^T u_i=1$ and $\lambda^T u_j=0$ for all $j\neq i$. Then by \eqref{eq:telescope}, we have
\[
0=\lambda^T(\rho(p)-I)=\lambda^T\sum_{j:a_j=1}u_j\bigl(f_j^TX_{j+1}^{a_{j+1}}\cdots X_t^{a_t}\bigr)=f_i^TX_{i+1}^{a_{i+1}}\cdots X_t^{a_t},
\]
forcing $f_i=0$, a contradiction. Therefore, $a_i=0$ for all $i\ne k$, which proves that
\begin{equation}\label{eq:lineunique}
\im(\rho(p)-I)\subseteq\langle u_k\rangle
\quad\Longrightarrow\quad \rho(p)\in\{I,X_k\}.
\end{equation}
Furthermore, restricting~\eqref{eq:telescope} to the prefix subgroup $P_{j-1}$ immediately gives
\begin{equation}\label{eq:prefiximage}
p\in P_{j-1}\quad\Longrightarrow\quad
\im(\rho(p)-I)\subseteq L_{j-1}:=\langle u_1,\ldots,u_{j-1}\rangle.
\end{equation}

We now apply~\eqref{eq:lineunique} and~\eqref{eq:prefiximage} to conjugates of the generators. Fix $1\le i<j\le t$. Since $[P_j:P_{j-1}]=2$, we have $P_{j-1}\unlhd P_j$, so
\[
x_i^{x_j}\in P_{j-1}\qquad\text{and}\qquad
Y:=X_j^{-1}X_iX_j\in\rho(P_{j-1}).
\]
Using $X_j^{-1}=X_j$, we compute
\[
\im(Y-I)=X_j^{-1}\langle u_i\rangle
=\langle u_i+(f_j^Tu_i)u_j\rangle.
\]
By~\eqref{eq:prefiximage}, this $1$-dimensional subspace lies in $L_{j-1}$. Since $u_i\in L_{j-1}$ while $u_j\notin L_{j-1}$ by~\eqref{eq:independent}, it follows that $f_j^Tu_i=0$. Hence $Y$ satisfies $\im(Y-I)=\langle u_i\rangle$, so~\eqref{eq:lineunique} forces $Y=X_i$.

In turn, $f_j^Tu_i=0$ gives $X_j^{-1}u_i=u_i$, and therefore
\[
Y=I+(X_j^{-1}u_i)(f_i^TX_j)
 =I+u_i\bigl(f_i^T+(f_i^Tu_j)f_j^T\bigr).
\]
Comparing this with $Y=X_i=I+u_if_i^T$ yields $(f_i^Tu_j)\,u_if_j^T=0$. Since $u_if_j^T\ne 0$, we obtain $f_i^Tu_j=0$. Varying $i<j$ and recalling that $f_i^Tu_i=0$, we conclude that
\begin{equation}\label{eq:crosszero}
f_i^Tu_j=0\qquad(1\le i,j\le t).
\end{equation}

Set $L=\langle u_1,\ldots,u_t\rangle$. Since $d=t+1$, the subspace $L$ is a hyperplane of $U$. By~\eqref{eq:crosszero}, $(X_i-I)u_j=u_i(f_i^Tu_j)=0$ for all $1\leq i,j\leq t$. It follows that $L$ is contained in the null space of $X_i-I$. Since $X_i-I$ has rank one, $\ker(X_i-I)=L$ for every $i$. Thus $F_i=\bigcap_{j=1}^i\ker(X_j-I)=L$. Because $t\ge 2$, this implies $F_1=L=F_2$, contradicting~\eqref{eq:strictchain}. Thus $d=t+1$ is impossible, and we conclude that $d\ge t+2$.
\end{proof}

\begin{remark}\label{rem:boundary}
Proposition~\ref{lem:dimension} requires neither faithfulness nor absolute irreducibility of $U$. On the other hand, the bound can fail for an abstract chain of length $t=1$ satisfying~\eqref{eq:chain}. Indeed, in $H=\GL_2(2)$, the elements
\[
x_1=\begin{pmatrix}1&1\\0&1\end{pmatrix},\qquad
g=\begin{pmatrix}0&1\\1&0\end{pmatrix}
\]
generate $H$, whose natural $\F_2$-module $U$ is irreducible with noncyclic image. Taking $P=\langle x_1\rangle$, we have $t=1$ and $\dim_{\F_2}U=2$.
\end{remark}

\section{\texorpdfstring{Tetravalent $t$-transitive edge-transitive Cayley graphs with $t\in\{\frac{1}{2}, 1\}$}{Non-2-arc-transitive tetravalent Cayley graphs}}\label{sec:central}
Throughout this section, we shall use the following notation.

\medskip
\noindent{\bf Hypothesis~I.}\
\begin{itemize}
  \item Let $\Gamma=\Cay(T, S)$ be a connected tetravalent Cayley graph of a non-abelian simple group $T$.
  \item Let $R=R(T)$, and let $R\leq A\leq\Aut(\Gamma)$ be such that $A$ is edge-transitive but not $2$-arc-transitive on $\Gamma$.
  \item Let $Q$ be the largest normal $2$-subgroup of $A$.
  \item Let $v$ be a vertex of $\Gamma$, and let $B=A_v$.
\end{itemize}

The goal of this section is to prove the following theorem.

\begin{theorem}\label{thm:normal}
Under Hypothesis~I, suppose that $R\ntrianglelefteq A$ and put $X=\langle R^A\rangle$. Then
\begin{enumerate}
\renewcommand{\theenumi}{\roman{enumi}}
\renewcommand{\labelenumi}{\textup{(\theenumi)}}
\item\label{it:normal-closure} $(X,R)\cong(A_{2^a}, A_{2^a-1})$ for some $a\geq3$;

\item\label{it:normal-index} $|\Aut(\Gamma):X|=|\Aut(T,S)|$.
\end{enumerate}
\end{theorem}

We shall prove this theorem by a series of lemmas. We first make an easy observation. Since $A\leq\Aut(\Gamma)$ is edge-transitive but not $2$-arc-transitive on $\Gamma$, by Lemma~\ref{lem:local}, $B$ is a $2$-group. Since $R$ is regular on $V\Gamma$, we have the factorization
\begin{equation}\label{eq:regularfactor}
A=RB,\qquad R\cap B=1,\qquad |A|=|R||B|.
\end{equation}

\begin{lemma}\label{lem:quotient}
Every intransitive normal subgroup of $A$ is contained in $Q$. Moreover, $Q$ is semiregular on $V\Gamma$, $\Gamma$ is a normal cover of $\Gamma_Q$ and $A/Q\leq\Aut(\Gamma_Q)$ is edge-transitive on $\Gamma_Q$.
\end{lemma}
\begin{proof}
Let $N\unlhd A$ be intransitive on $V\Gamma$. Since $N\cap R\unlhd R$ and $R$ is simple, $N\cap R$ is either $1$ or $R$. The latter is impossible because $R$ is transitive whereas $N$ is intransitive, so $N\cap R=1$. From $NR\le A$ we obtain
\[
|N|=|NR:R|\mid |A:R|=|B|,
\]
so $N$ is a normal $2$-subgroup of $A$, and hence $N\le Q$. Note also that $Q$ itself is intransitive on $V\Gamma$, for otherwise $|V\Gamma|=|R|$ would divide $|Q|$, contradicting that $R$ is non-abelian simple.

Since $A$ is vertex- and edge-transitive on $\Gamma$ and $Q\unlhd A$, the valency of $\Gamma_Q$ divides $4$. As $R$ is transitive on the $Q$-orbits and has no subgroup of index $2$, $\Gamma_Q$ has valency $2$ or $4$. Let $K$ be the kernel of the action of $A$ on $V(\Gamma_Q)$. Then $K=QK_v$ is a $2$-group. If $\Gamma_Q$ has valency $2$, then $\Gamma_Q$ is a cycle and $A/K$ is solvable. This forces $A$ to be solvable, contrary to $R\leq A$. Therefore, $\Gamma_Q$ has valency $4$, and hence $\Gamma$ is a normal cover of $\Gamma_Q$. It follows that $K$ is semiregular on $V(\Gamma)$, and hence $K=Q$ and $A/Q\leq\Aut(\Gamma_Q)$ is vertex- and edge-transitive on $\Gamma_Q$.
\end{proof}

In the following, for each $G\leq A$, we let $\bar G=GQ/Q$.

\begin{lemma}\label{lem:frattini}
The Frattini quotient $V=Q/\Phi(Q)$ is naturally an $\F_2\overline A$-module. If $R$ does not centralize $Q$, then $\bar R$ acts nontrivially on $V$. Moreover,
\[
\dim_{\F_2}V=\log_2|Q/\Phi(Q)|\le\log_2|Q|.
\]
\end{lemma}
\begin{proof}
Since $\Phi(Q)$ is characteristic in $Q$ and $Q\unlhd A$, we have $\Phi(Q)\unlhd A$. Writing the action on the left to match our convention for linear representations,
\[
a\cdot(q\Phi(Q))=(aqa^{-1})\Phi(Q)\qquad(a\in A,\ q\in Q)
\]
defines an $\F_2A$-module structure on $V$. Because the commutator subgroup $[Q,Q]\le\Phi(Q)$, $Q$ acts trivially on $V$.

If $\bar R$ acted trivially on $V$, then the image of $R$ under the conjugation homomorphism $A\to\Aut(Q)$ would lie in the kernel of $\Aut(Q)\to\Aut(Q/\Phi(Q))$, which is a $2$-group by Lemma~\ref{lem:basic}(2). Since a non-abelian simple group has no nontrivial homomorphism into a $2$-group, $R$ would centralize $Q$, a contradiction. The dimension bound is immediate from $|V|=|Q/\Phi(Q)|\le |Q|$.
\end{proof}

Below we record a standard observation on composition factors.

\begin{lemma}\label{lem:detection}
Let $J$ be a non-abelian simple subgroup of a group $H$, and let $V$ be a finite-dimensional $\F_2H$-module. If $J$ acts nontrivially on $V$, then there exists an irreducible $H$-composition factor $U$ of $V$ on which $J$ acts nontrivially. In particular, $H$ has noncyclic image on $U$, and $\dim_{\F_2}U\le\dim_{\F_2}V$.
\end{lemma}
\begin{proof}
Let $0=V_0<V_1<\cdots<V_s=V$ be an $H$-composition series of $V$. If $J$ acted trivially on every factor $V_i/V_{i-1}$, then with respect to a basis adapted to this series, the image of $J$ would consist of block unitriangular matrices over $\F_2$, which form a finite $2$-group. Since $J$ is non-abelian simple, this would force $J$ to act trivially on $V$, a contradiction.

Thus $J$ acts nontrivially on some composition factor $U=V_i/V_{i-1}$. By simplicity of $J$, this action is faithful on $J$, so the image of $H$ on $U$ contains an isomorphic copy of $J$ and is therefore noncyclic. Clearly $\dim_{\F_2}U\le\dim_{\F_2}V$.
\end{proof}

Now we shall use Proposition~\ref{lem:dimension} to prove the following lemma which plays a key role in the proof of Theorem~\ref{thm:normal}.

\begin{lemma}\label{thm:central}
$R$ centralizes $Q$.
\end{lemma}

\begin{proof}
If $Q=1$, the result is trivial. If $B^{\Gamma(v)}$ is semiregular, then Lemmas~\ref{lem:local} and~\ref{lem:quotient} give $|Q|\le |B|\le 4$, so $\Aut(Q)$ is solvable. The non-abelian simple group $R$ must map trivially into $\Aut(Q)$, whence $R$ centralizes $Q$.

It remains to consider the cases $B^{\Gamma(v)}\cong\mathcal L_{2,\chi}$ with $\chi\in\{1,2\}$. Suppose for a contradiction that $R$ does not centralize $Q$. By Lemma~\ref{lem:quotient}, $\overline A\leq\Aut(\Gamma_Q)$ is vertex- and edge-transitive on $\Sigma:=\Gamma_Q$, and $Q$ is semiregular on $V\Gamma$. Hence $\overline A_{v^Q}=BQ/Q\cong B$. The covering projection maps $\Gamma(v)$ bijectively onto $\Sigma(v^Q)$ and intertwines the two actions, so $\overline A_{v^Q}^{\Sigma(v^Q)}\cong B^{\Gamma(v)}\cong\mathcal L_{2,\chi}$.
Applying Proposition~\ref{lem:graphchain} to this action, we obtain a subgroup $P\le\overline A_{v^Q}$ and an element $g\in\overline A$ such that, for $H=\langle P,g\rangle$, we have
\[
H\unlhd\overline A,\qquad |\overline A:H|\le 2, \qquad |P|=2^t,\qquad |B|=\chi 2^t,
\]
with $t\ge 2$ and involutory generators $x_1,\ldots,x_t$ of $P$ satisfying the hypotheses in \eqref{eq:chain}.
Since $\bar R\cong R$ is perfect, Proposition~\ref{lem:graphchain} also gives $\bar R\le H$.

By Lemma~\ref{lem:frattini}, $\bar R$ acts nontrivially on the $\F_2\overline A$-module $V=Q/\Phi(Q)$. Restricting $V$ to $H$ and applying Lemma~\ref{lem:detection} with $J=\bar R$, we obtain an irreducible $\F_2H$-composition factor $U$ of $V$ on which $H$ has noncyclic image. Proposition~\ref{lem:dimension} then yields $\dim_{\F_2}U\ge t+2$. Combining this with Lemmas~\ref{lem:quotient} and~\ref{lem:frattini}, we obtain
\begin{equation}\label{eq:central-contradiction}
\begin{aligned}
t+2&\le\dim_{\F_2}U\le\dim_{\F_2}V\\
&=\log_2|Q/\Phi(Q)|\le\log_2|Q|\\
&\le\log_2|B|=t+\log_2\chi\le t+1,
\end{aligned}
\end{equation}
a contradiction. Therefore $R$ centralizes $Q$.
\end{proof}

\begin{lemma}\label{lem:index}
Let $G$ be a finite group with $O_2(G)=1$, and let $J\le G$ be a non-abelian simple subgroup of $2$-power index. Then the normal closure $N=\langle J^G\rangle$ is non-abelian simple, and either $N=J$ or $(N,J)\cong(A_{2^a},A_{2^a-1})$ for some $a\ge 3$.
\end{lemma}
\begin{proof}
Let $M$ be a minimal normal subgroup of $G$. Since $M\cap J\unlhd J$ and $J$ is simple, $M\cap J$ is either $1$ or $J$. If $M\cap J=1$, then $|M|=[MJ:J]$ divides $[G:J]$. Thus $M$ would be a nontrivial normal $2$-subgroup of $G$, contrary to $O_2(G)=1$. Hence $J\le M$.

Write $M=L_1\times\cdots\times L_s$ as a direct product of isomorphic simple groups $L_i\cong L$. Since $J\le M$, the simple group $L$ is non-abelian. Suppose that $s>1$. Since $L_1\unlhd M$, $L_1\cap J$ is either $1$ or $J$. For the former, $|L_1|=|JL_1:J|\mid |M:J|$, forcing $|L_1|$ to be a $2$-power. This is impossible because $L_1$ is non-abelian simple. For the latter, we have $J\leq L_1$, and $|M: L_1|\mid |M: J|$, forcing $|L_2\times\cdots\times L_s|$ to be a $2$-power. This is impossible because each $L_i$ is non-abelian simple. Therefore, we have $s=1$ and $M$ is non-abelian simple. Since $1\ne N\unlhd M$, we have $N=M$. If $J<M=N$, then inspecting Guralnick's classification of subgroups of prime-power index in simple groups~\cite[Theorem~1]{Gur}, we obtain that $(N,J)\cong(A_{2^a},A_{2^a-1})$ for some $a\ge 3$, as required.
\end{proof}

We are now ready to prove Theorem~\ref{thm:normal}.

\begin{proof}[Proof of Theorem~\ref{thm:normal}]
(\ref{it:normal-closure})\enspace The group $X$ is perfect since it is generated by conjugates of $R$. As $|A:X|$ divides $|A:R|=|A_v|$ with $v\in V\Gamma$, the quotient $A/X$ is a $2$-group. Thus $X=A^{(\infty)}$, the last term of the derived series of $A$. Put $Q=O_2(A)$. By Lemma~\ref{thm:central}, $Q$ centralizes every conjugate of $R$, so $K:=X\cap Q\le Z(X)$.

Let $\pi:A\to\overline A=A/Q$ be the quotient map and put $\bar R=\pi(R)$ and $M=\pi(X)$. Since $O_2(\overline A)=1$ and $[\overline A:\bar R]$ is a power of $2$, Lemma~\ref{lem:index} shows that $M=\langle\bar R^{\,\overline A}\rangle$ is simple. If $M=\bar R$, then $X=RK$ and $X=X'=(RK)'=R$, contrary to $R\ntrianglelefteq A$. Hence $(M,\bar R)\cong(A_n,A_{n-1})$ for some $n=2^a$ with $a\ge 3$. Thus $X/K\cong M\cong A_n$. Since $X/K$ is centerless and $K\le Z(X)$, we have $K=Z(X)$. As $X=X'$, $K$ is a quotient of the Schur multiplier of $A_n$, which has order $2$ for $n\geq8$ (see~\cite[Theorem~5.1.4]{KL}). Suppose that $K\ne1$. Then $X$ is the double cover $2.A_n$. All subgroups of $X$ of index $n$ are conjugate and isomorphic to a group $Y$ satisfying $Y'=Y$, $Z(Y)\cong C_2$ and $Y/Z(Y)\cong A_{n-1}$ (see~\cite[Proposition~2.6]{DFZ}).
However, $R\times (X\cap Q)$ is a subgroup of $X$ of index $n$ with a nontrivial abelian quotient $K$, a contradiction. We therefore conclude that $X\cap Q=1$. It then follows that $X\cong M\cong A_n$ and $R\cong A_{n-1}$.

\smallskip
\noindent\textup{(\ref{it:normal-index})}\enspace By the proof of \textup{(\ref{it:normal-closure})}, $Q$ centralizes $X$. Since $Z(X)=1$, the normal subgroup $C_A(X)$ embeds in the $2$-group $A/X$. Hence $C_A(X)=Q$ and $XQ=X\times Q$. Conjugation embeds $A/Q$ in $\Aut(X)\cong S_n$ with $XQ/Q$ mapping onto $A_n$, so $|A: XQ|\le 2$.

Since $S_n$ permutes the point-stabilizers of $A_n$, every $A$-conjugate of $R$ is an $X$-conjugate of $R$. It follows that $A=XN_A(R)$. Since $N_X(R)=R$ and $R$ is regular on vertices, we have
\[
 |A:X|=|N_A(R):R|=|N_A(R)_v|.
\]

Let $v$ be the identity of $T$. Then $N_A(R)_v\le\Aut(T,S)$, with equality when $A=\Aut(\Gamma)$ (see~\cite[Lemma~2.1]{FLX}). Since $S$ generates $T$, the $2$-group $N_A(R)_v$ acts faithfully on the four elements of $S$, so $|A:X|\le 8$.

Put $F=\Aut(\Gamma)$. Since $R\ntrianglelefteq F$ and $T\cong A_{n-1}\notin\EE_2$, $F$ is not $2$-arc-transitive by Du and Feng~\cite[Theorem~1.1]{DF}. By \textup{(\ref{it:normal-closure})} applied to $F$, $\langle R^F\rangle$ contains $X$ and has the same order, so $\langle R^F\rangle=X$. Taking $A=\Aut(\Gamma)$, we have $N_A(R)_v=\Aut(T,S)$ and hence $|\Aut(\Gamma):X|=|\Aut(T,S)|$, as required.
\end{proof}

\section{\texorpdfstring{Examples of tetravalent non-normal Cayley graphs of $A_{2^a-1}$ with $a\geq3$}{Examples of tetravalent non-normal Cayley graphs on alternating groups}}\label{sec:constructions}

In this section we establish the existence of connected tetravalent edge-transitive non-normal Cayley graphs on $A_{2^a-1}$ for each $a\geq3$.

\begin{example}\label{exam-a7}
Let $T=(A_8)_1\cong A_7$ and let $\Gamma=\Cay(T, S)$, where
\begin{equation*}
\begin{split}
S=\{&(3\ 5)(4\ 6),\ (3\ 8)(4\ 5),\ (2\ 5)(3\ 6),\ (2\ 6)(3\ 7)\}.
\end{split}
\end{equation*}
By Magma~\cite{BCP}, $\langle S\rangle=T$, $\Aut(\Gamma)\cong S_8$, and $\Gamma$ is $1$-transitive. Furthermore, the socle of $\Aut(\Gamma)$ is not edge-transitive on $\Gamma$.
\end{example}

\pagebreak[3]
\begin{proposition}\label{exam:arc-trans}
For each $a\geq3$, there exists a connected tetravalent $1$-transitive non-normal Cayley graph on $A_{2^a-1}$.
\end{proposition}

\begin{proof}
By Example~\ref{exam-a7}, there exists a connected tetravalent $1$-transitive non-normal Cayley graph on $A_{7}$. For each $a\geq4$, from Spiga and Xia~\cite[Section~3]{SX} we see that there exist three involutions $x,y,z$ of $A_{2^a-1}$ such that $\Gamma=\Cay(A_{2^a-1}, \{xy,xz,yx,zx\})$ is a connected tetravalent Cayley graph on $A_{2^a-1}$ and $\Aut(\Gamma)$ has a subgroup $A\cong A_{2^a}$ containing $R(A_{2^a-1})$ and acting half-arc-transitively on $\Gamma$. Furthermore, the stabilizer $A_1$ of the identity of $A_{2^a-1}$ in $A$ has two orbits $\{xy,xz\}$ and $\{yx,zx\}$ on $\Gamma(1)=\{xy,xz,yx,zx\}$. Clearly, conjugation by $x$ preserves $\{xy,xz,yx,zx\}$ and interchanges $\{xy,xz\}$ and $\{yx,zx\}$. This implies that $\Gamma$ is arc-transitive. Since $A$ is simple and $1<R(A_{2^a-1})<A$, $\Gamma$ is non-normal. Observe that $A_{2^a-1}\notin\mathcal{E}_2$. By Du and Feng~\cite[Theorem~1.1]{DF}, $\Gamma$ is not $2$-arc-transitive. So $\Gamma$ is a connected tetravalent $1$-transitive non-normal Cayley graph on $A_{2^a-1}$, as required.
\end{proof}

Below we shall show that for each $a\geq4$, there exists a connected tetravalent half-arc-transitive non-normal Cayley graph on $A_{2^a-1}$.

Let $G$ be a finite group with a core-free subgroup $H$ and let $g\in G\setminus H$. The {\em coset graph} $\Cos(G, H, H\{g, g^{-1}\}H)$ is the graph with vertex set $[G : H] = \{Hx \mid x \in G\}$ such that $Hx$ and $Hy$ are adjacent if and only if $yx^{-1}\in H\{g, g^{-1}\}H$. Let $\Gamma = \Cos(G, H, H\{g, g^{-1}\}H)$. It is easy to see that $G$ acts faithfully on $V(\Gamma)$ by right multiplication and that this action induces a subgroup of automorphisms of $\Gamma$. For convenience, we shall view $G$ as a subgroup of $\Aut(\Gamma)$.

\begin{lemma}
\label{lem:cosetgraph2}
Let $G$ be a finite group with a core-free subgroup $H$ and an element $g\in G\setminus H$. Let $\Gamma=\Cos(G, H, H\{g, g^{-1}\}H)$. Then the following all hold:
\begin{enumerate}
  \item [{\rm (1)}]\ $\Gamma$ is $G$-vertex-transitive and $G$-edge-transitive;
  \item [{\rm (2)}]\ $\Gamma$ is $G$-arc-transitive if and only if $HgH = Hg^{-1}H$;
  \item [{\rm (3)}]\ $\Gamma$ is connected if and only if $G = \langle H, g\rangle$;
  \item [{\rm (4)}]\ The valency of $\Gamma$ is equal to $|H: H^g\cap H|$ if $HgH=Hg^{-1}H$, and is equal to $2|H: H^g\cap H|$ otherwise.
\end{enumerate}
\end{lemma}

\begin{example}\label{exam-a15}
Let $x,y,a,b,c,d\in S_{16}$ be defined as follows:
\[
\begin{array}{l}
x=(1, 5, 11, 12)(2, 9, 10, 15, 13, 4, 14, 7, 6)(3, 8),\\
y=(1, 10, 14, 6, 7, 13, 9, 5, 11, 8, 3, 15, 2, 4, 12),\\
a=(1, 2)(3, 6)(4, 7)(5, 12)(8, 16)(9, 13)(10, 15)(11, 14),\\
b=(1, 3)(2, 6)(4, 9)(5, 10)(7, 13)(8, 14)(11, 16)(12, 15),\\
c=(1, 4)(2, 7)(3, 9)(5, 11)(6, 13)(8, 15)(10, 16)(12, 14),\\
d=(1, 5)(2, 8)(3, 10)(4, 11)(6, 14)(7, 15)(9, 16)(12, 13).
\end{array}
\]

Let $H=\langle a,b,c,d\rangle$, $T=\langle x,y\rangle$ and $X=\langle H,x\rangle$. By Magma~\cite{BCP}, we have $T\cong A_{15}$ which is the stabilizer of the point $16$ in $X=A_{16}$, and $H\cong D_8\times C_2$ is a regular subgroup of $A_{16}$. Furthermore, $HxH=HyH$, $HxH\ne Hx^{-1}H$ and $|H: H^x\cap H|=2$.
Let $\Gamma=\Cos(X, H, H\{x,x^{-1}\}H)$. Then $\Gamma$ is a connected tetravalent graph and $X$ is half-arc-transitive on $\Gamma$. Furthermore, since $T\cap H=1$, $T$ acts regularly on the vertex set of $\Gamma$. So $\Gamma\cong\Cay(T,\{x,y,x^{-1},y^{-1}\})$. With the help of Magma~\cite{BCP}, we may verify that $\Aut(T, \{x,y,x^{-1},y^{-1}\})=1$. By Theorem~\ref{thm:normal}\textup{(\ref{it:normal-index})}, we have $\Aut(\Gamma)=X$, and hence $\Gamma$ is a connected tetravalent half-arc-transitive non-normal Cayley graph on $A_{15}$.
\end{example}

\begin{example}\label{exam-a31}
Let $x,y,a,b,c,d,e\in S_{32}$ be defined as follows:
\[
\begin{array}{@{}r@{\;}l@{}}
x=&(1, 4, 14, 26, 30, 28, 27, 29, 25, 10, 7, 3)(2, 11, 5, 15, 20, 31, 22, 17,
        18, 12, 6, 8, 23, 16, 21, 19, 13)\\
        &(9, 24),\\
y=&(1, 3, 11, 23, 26, 22, 17, 8, 14, 16, 10, 2, 4, 12, 15, 19, 13, 18, 5, 6,
        7)(9, 24, 29, 25, 21)\\
        &(20, 31, 30, 28, 27),\\
a=&(1, 2)(3, 7)(4, 8)(5, 9)(6, 17)(10, 13)(11, 18)(12, 19)(14, 20)(15, 27)(16,
        28)(21, 24)\\
        &(22, 25)(23, 29)
        (26, 32)(30, 31),\\
b=&(1, 3)(2, 7)(4, 11)(5, 12)(6, 13)(8, 18)(9, 19)(10, 17)(14, 23)(15, 24)(16,
        25)(20, 29)\\
        &(21, 27)(22, 28)(26, 31)(30, 32),\\
c=&(1, 4)(2, 8)(3, 11)(5, 14)(6, 15)(7, 18)(9, 20)(10, 21)(12, 23)(13, 24)(16,
        26)(17, 27)\\
        &(19, 29)(22, 30)(25, 31)(28, 32),\\
d=&(1, 5)(2, 9)(3, 12)(4, 14)(6, 16)(7, 19)(8, 20)(10, 22)(11, 23)(13, 25)(15,
        26)(17, 28)\\
        &(18, 29)(21, 30)(24, 31)(27, 32),\\
e=&(1, 6)(2, 10)(3, 13)(4, 15)(5, 16)(7, 17)(8, 21)(9, 22)(11, 24)(12, 25)(14,
        26)(18, 27)\\
        &(19, 28)(20, 30)(23, 31)(29, 32).
\end{array}
\]
Let $H=\langle a,b,c,d,e\rangle$, $T=\langle x,y\rangle$ and $X=\langle H,x\rangle$. By Magma~\cite{BCP}, we have $T\cong A_{31}$ which is the stabilizer of the point $32$ in $X=A_{32}$, and $H\cong D_8\times C_2\times C_2$ is a regular subgroup of $A_{32}$. Furthermore, $HxH=HyH$, $HxH\ne Hx^{-1}H$ and $|H: H^x\cap H|=2$.
Let $\Gamma=\Cos(X, H, H\{x,x^{-1}\}H)$. Then $\Gamma$ is a connected tetravalent graph and $X$ is half-arc-transitive on $\Gamma$. Furthermore, since $T\cap H=1$, $T$ acts regularly on the vertex set of $\Gamma$. So $\Gamma\cong\Cay(T,\{x,y,x^{-1},y^{-1}\})$. With the help of Magma~\cite{BCP}, we may verify that $\Aut(T, \{x,y,x^{-1},y^{-1}\})=1$. By Theorem~\ref{thm:normal}\textup{(\ref{it:normal-index})}, we have $\Aut(\Gamma)=X$, and hence $\Gamma$ is a connected tetravalent half-arc-transitive non-normal Cayley graph on $A_{31}$.
\end{example}

\begin{proposition}\label{prop:small}
For $a\geq4$ and $n=2^a$, there is a connected tetravalent half-arc-transitive non-normal Cayley graph on $A_{n-1}$ with full automorphism group $A_n$.
\end{proposition}
\begin{proof}
For $a=4,5$, by Examples~\ref{exam-a15}--\ref{exam-a31}, there is a connected tetravalent half-arc-transitive non-normal Cayley graph on $A_{2^a-1}$ with full automorphism group $A_{2^a}$. For $a=6$, see Spiga~\cite{Spiga2016} and the independent construction on $A_{63}$ in Sections~2 and~3 of Supplementary material~S1.
Xia~\cite[Theorem~1.2]{Xia} constructed such a Cayley graph on $A_{2^a-1}$ for each $a\ge 7$.
\end{proof}

\section{Proofs of the main results}\label{sec:completion}

\subsection{\texorpdfstring{Proof of Theorem~\ref{thm:main}}{Proof of Theorem 1.1}}\label{subsec:mainproof}

\emph{Necessity.} Let $\Gamma={\rm Cay}(T, S)$ be a connected tetravalent edge-transitive Cayley graph. If $\Gamma$ is normal, then $\Aut(\Gamma)=R(T)\rtimes\Aut(T,S)$, giving (1). Suppose now that $\Gamma$ is non-normal. If $\Gamma$ is $2$-arc-transitive, then by Du and Feng~\cite[Theorem~1.1]{DF}, $\Aut(\Gamma)$ has a normal simple arc-transitive subgroup $L$ containing $R(T)$. Either $(T,L)=(M_{11},M_{12})$ or
\[
(T,L)=(A_{n-1},A_n)\qquad\text{for some }n\in\{24,36,72,144,432,11664\}.
\]
Thus $T$ is isomorphic to a group in $\EE_2$, giving (2)(b).

Next assume that $\Gamma$ is not $2$-arc-transitive. Then $\Gamma$ is either $1$-transitive or half-arc-transitive, and $\Aut(\Gamma)_v$ is a $2$-group by Lemma~\ref{lem:local}. Applying Theorem~\ref{thm:normal}\textup{(\ref{it:normal-closure})} with $A=\Aut(\Gamma)$ and $R=R(T)$ gives $T\cong A_{2^a-1}$ for some $a\ge 3$, as in (2)(a).

\emph{Sufficiency.} By Proposition~\ref{exam:arc-trans}, there is a connected tetravalent edge-transitive non-normal Cayley graph on $A_{2^a-1}$ for each $a\geq3$.
For each of the seven groups $T$ in (2)(b), there is a connected tetravalent $2$-arc-transitive non-normal Cayley graph on $T$. See Conder~\cite[Section~3]{Conder} for $A_{11663}$ and Du and Feng~\cite[p.~4566]{DF} for the other six groups. \qed

\subsection{Proof of Corollaries~\ref{cor:split} and \ref{cor:directed}}\label{subsec:orientations}

We first make an easy observation.

\noindent\emph{Observation.}\ A vertex-transitive group $G$ of automorphisms of a connected digraph of out-valency $2$ is either regular on vertices or arc-transitive. Indeed, if $G$ is not arc-transitive, then $G_v$ fixes both out-neighbors of $v$. Thus $G_v\le G_w$ for every arc $(v,w)$, and equality holds by vertex-transitivity. By connectedness all vertex-stabilizers coincide and hence are trivial.

\begin{lemma}\label{lem:eight}
Let $\Gamma=\Cay(T, S)$ be a connected tetravalent Cayley graph on a non-abelian simple group $T$. Let $R=R(T)$, and let $R\leq A\le\Aut(\Gamma)$ be such that $A$ is half-arc-transitive on $\Gamma$. If $R\ntrianglelefteq A$, then the normal closure $X=\langle R^A\rangle$ is half-arc-transitive on $\Gamma$, and $R\cong A_{2^a-1}$ for some $a\ge 4$.
\end{lemma}
\begin{proof}
Since $R\ntrianglelefteq A$ and $A$ is half-arc-transitive on $\Gamma$, by Lemma~\ref{lem:local} and Theorem~\ref{thm:normal}\textup{(\ref{it:normal-closure})}, we have $X\cong A_n$ and $R\cong A_{n-1}$ for some $n=2^a\ge 8$. Let $v$ be the identity of $T$ and let $H=X_v$.

Choose one of the two arc-orbits of $A$ to orient $\Gamma$. The group $X$ preserves this orientation and is vertex-transitive since it contains $R$. As $|H|=n>1$, the preceding observation implies that $X$ is transitive on the arcs of the resulting digraph. Hence $X$ is edge-transitive on $\Gamma$ and, since $X\le A$, it is half-arc-transitive.

It remains to exclude the case when $a=3$. Suppose that $n=8$. The local action of $H$ preserves the in- and out-neighbor sets, and is not semiregular by Lemma~\ref{lem:local} since $|H|=8$. Hence $H^{\Gamma(v)}\cong\mathcal L_{2,1}$. Apply Proposition~\ref{lem:graphchain} with $P=H$ and $t=3$. Since $X$ is perfect, we obtain involutions $x_1,x_2,x_3$ generating $H$ and an element $g\in X$ such that
\[
 X=\langle H,g\rangle,\qquad x_1^g=x_2,\qquad x_2^g=x_3,\qquad
 W=\langle x_1,x_2\rangle\cong C_2^2.
\]
Since $H=\langle W, W^g\rangle$ has order eight, $W$ and $W^g$ are distinct Klein four subgroups. Furthermore, either
$H=\langle x_1,x_2,x_3\rangle\cong C_2^3$ or $H=\langle x_1,x_2,x_3\mid x_1^2=x_2^2=x_3^2=(x_1x_2)^2=(x_2x_3)^2=1, (x_1x_3)^2=x_2\rangle\cong D_8$.

Note that $X=RH$ with $X\cong A_8, R\cong A_7$ and $R\cap H=1$. Set $\Omega=\{Rh: h \in H\}$. Then $X$ acts faithfully on $\Omega$ by right multiplication. So we may view $X$ as the alternating group on $\Omega$, and $R$ is the stabilizer of the point $R$ in $X$. However, by Magma~\cite{BCP}, if $H\cong C_2^3$, then for every $g\in X$ satisfying $\langle x_1,x_2\rangle^g=\langle x_2,x_3\rangle$, we have $\langle H, g\rangle<X$, and if $H\cong D_8$, then $\langle x_1,x_2\rangle$ and $\langle x_2,x_3\rangle$ are not conjugate in $X$. This is a contradiction.
\end{proof}

\begin{proof}[Proof of Corollary~\ref{cor:split}]
For (1), necessity follows from Theorem~\ref{thm:main}, and the sufficiency follows from Proposition~\ref{exam:arc-trans}.

For (2), necessity follows from Lemma~\ref{lem:eight} with $A=\Aut(\Gamma)$. The sufficiency is obtained by Proposition~\ref{prop:small}.
\end{proof}

\begin{proof}[Proof of Corollary~\ref{cor:directed}]
For $a\ge 4$, orient the Spiga--Xia graph in the proof of Proposition~\ref{exam:arc-trans} by taking one of the two arc-orbits of $A\cong A_{2^a}$. This gives a connected Cayley digraph of out-valency $2$ on $T=A_{2^a-1}$. It is non-normal since $A$ preserves the orientation and $R(T)\ntrianglelefteq A$.

Next we prove the necessity. Let $\Sigma={\rm Cay}(T, \Omega)$ be a connected non-normal Cayley digraph of out-valency $2$. Let $v$ be the identity of $T$, and let $A=\Aut(\Sigma)$, $R=R(T)$ and $B=A_v$. Since $R<A$ and $R$ is regular, $B\ne 1$. By the observation preceding Lemma~\ref{lem:eight}, $A$ is arc-transitive on $\Sigma$.

If one arc of $\Sigma$ has its reverse in $\Sigma$, then so does every arc. In that case $\Omega=\Omega^{-1}$, so the two elements of $\Omega$ generate a cyclic or dihedral group, contrary to $\langle\Omega\rangle=T$. Hence $\Omega\cap\Omega^{-1}=\varnothing$.

Let $S=\Omega\cup\Omega^{-1}$ and let $\Gamma=\Cay(T, S)$. Then $R\leq A\leq\Aut(\Gamma)$ and $A$ is transitive on the edges of $\Gamma$. Thus $\Gamma$ is tetravalent and $A$-half-arc-transitive, as $A$ preserves the orientation. Since $R\ntrianglelefteq A$, Lemma~\ref{lem:eight} gives $T\cong A_{2^a-1}$ for some $a\ge 4$.
\end{proof}

\bookmarksetup{startatroot}
\section*{Supplementary material}
Supplementary material~S1 describes the computations for Examples~\ref{exam-a7}, \ref{exam-a15} and~\ref{exam-a31} and Lemma~\ref{lem:eight} (Tables~S1 and~S2). It also gives an independent construction for $a=6$ in Proposition~\ref{prop:small}. The archive contains the Magma script (\texttt{verify\_cay\_jctb.m}) and its reference output (\texttt{expected\_output.txt}).

\section*{Funding}
This work was supported by the Fundamental Research Funds for the Central Universities [grant number 2026JBZD034] and in part by the National Natural Science Foundation of China [grant numbers 12425111, 12331013]. The funders had no role in designing the study, collecting, analyzing or interpreting data, writing the manuscript or deciding to submit it for publication.

\section*{Declaration of competing interest}
The authors declare that they have no known competing financial interests or personal relationships that could have appeared to influence the work reported in this paper.

\section*{Declaration of generative AI use}
The authors used OpenAI Codex to help simplify the exposition of the proofs, check for errors and write the Magma code for the computations reported in this paper. The authors developed the key ideas and methods, reviewed and edited the output as needed, and independently verified all mathematical claims, proofs and citations. They take full responsibility for the content, accuracy, originality and integrity of the manuscript, including all AI-assisted material.


\begin{thebibliography}{99}
\setlength{\itemsep}{.30\baselineskip plus .05\baselineskip minus .04\baselineskip}
\bibitem{BCP}
W. Bosma, J. Cannon, C. Playoust, The Magma algebra system. I. The user language, J. Symbolic Comput. 24 (1997) 235--265.

\bibitem{BLX}
X.C. Bu, J.J. Li, B. Xia, Cayley digraphs of direct products of finite simple groups with out-valency two, Comm. Algebra 54 (2026) 2216--2225.

\bibitem{Conder}
M. Conder, On symmetries of Cayley graphs and the graphs underlying regular maps, J. Algebra 321 (2009) 3112--3127.

\bibitem{DF}
J.-L. Du, Y.-Q. Feng, Tetravalent $2$-arc-transitive Cayley graphs on non-abelian simple groups, Comm. Algebra 47 (2019) 4565--4574.

\bibitem{DFZ}
J.-L. Du, Y.-Q. Feng, J.-X. Zhou, Pentavalent symmetric graphs admitting vertex-transitive non-abelian simple groups, European J. Combin. 63 (2017) 134--145.

\bibitem{FLX}
X.G. Fang, C.H. Li, M.Y. Xu, On edge-transitive Cayley graphs of valency four, European J. Combin. 25 (2004) 1107--1116.

\bibitem{FLWX}
X.G. Fang, Z.P. Lu, J. Wang, M.Y. Xu, Cayley digraphs of finite simple groups with small out-valency, Comm. Algebra 32 (2004) 1201--1211.

\bibitem{FWZ}
X.G. Fang, J. Wang, S. Zhou, Classification of tetravalent $2$-transitive nonnormal Cayley graphs of finite simple groups, Bull. Aust. Math. Soc. 104 (2021) 263--271.

\bibitem{Gla}
G. Glauberman, Isomorphic subgroups of finite $p$-groups. I, Canad. J. Math. 23 (1971) 983--1022.

\bibitem{Gur}
R.M. Guralnick, Subgroups of prime power index in a simple group, J. Algebra 81 (1983) 304--311.

\bibitem{KL}
P. Kleidman, M. Liebeck, The Subgroup Structure of the Finite Classical Groups, London Mathematical Society Lecture Note Series, vol.~129, Cambridge University Press, Cambridge, 1990.

\bibitem{Li}
C.H. Li, Isomorphisms of finite Cayley graphs, Ph.D. thesis, The University of Western Australia, 1996.

\bibitem{Li1998}
C.H. Li, On isomorphisms of connected Cayley graphs, III, Bull. Aust. Math. Soc. 58 (1998) 137--145.

\bibitem{Menegazzo}
F. Menegazzo, Automorphisms of $p$-groups with cyclic commutator subgroup, Rend. Semin. Mat. Univ. Padova 90 (1993) 81--101.

\bibitem{Praeger1999}
C.E. Praeger, Finite normal edge-transitive Cayley graphs, Bull. Aust. Math. Soc. 60 (1999) 207--220.

\bibitem{Sims}
C.C. Sims, Graphs and finite permutation groups, Math. Z. 95 (1967) 76--86.

\bibitem{Spiga2016}
P. Spiga, Constructing half-arc-transitive graphs of valency four with prescribed vertex stabilizers, Graphs Combin. 32 (2016) 2135--2144.

\bibitem{SX}
P. Spiga, B. Xia, Constructing infinitely many half-arc-transitive covers of tetravalent graphs, J. Combin. Theory Ser. A 180 (2021) 105406.

\bibitem{Xia}
B. Xia, Tetravalent half-arc-transitive graphs with unbounded nonabelian vertex stabilizers, J. Combin. Theory Ser. B 147 (2021) 159--182.

\bibitem{Xu}
M.Y. Xu, Automorphism groups and isomorphisms of Cayley digraphs, Discrete Math. 182 (1998) 309--319.

\bibitem{XFWX1}
S.J. Xu, X.G. Fang, J. Wang, M.Y. Xu, On cubic $s$-arc transitive Cayley graphs of finite simple groups, European J. Combin. 26 (2005) 133--143.

\bibitem{XFWX2}
S.J. Xu, X.G. Fang, J. Wang, M.Y. Xu, 5-Arc transitive cubic Cayley graphs on finite simple groups, European J. Combin. 28 (2007) 1023--1036.

\end{thebibliography}
\end{document}